\documentclass[a4paper,11pt,twoside]{amsart}
\usepackage[english]{babel}
\usepackage[utf8]{inputenc}

\usepackage[a4paper,inner=3cm,outer=3cm,top=4cm,bottom=4cm,pdftex]{geometry}
\usepackage{fancyhdr}
\usepackage{color}
\usepackage{bold-extra}
\usepackage{ mathrsfs }

\usepackage{comment}
\usepackage{graphics}
\usepackage{aliascnt}
\usepackage[pdftex,citecolor=green,linkcolor=black,linkbordercolor={1 1 1}]{hyperref}

\usepackage{amsmath}
\usepackage{amsfonts}
\usepackage{amssymb}
\usepackage{amsthm}
\usepackage{comment}
\usepackage{mathtools}
\usepackage{enumerate}
\usepackage{enumitem} 
\usepackage{bm}

\newtheorem{theorem}{Theorem}[section]

\newtheorem{corollary}[theorem]{Corollary}

\newtheorem{lemma}[theorem]{Lemma}

\theoremstyle{definition}
\newtheorem{definition}[theorem]{Definition}

\numberwithin{equation}{section}

\newcommand\F{\mathbb{F}}
\newcommand\E{\mathbb{E}}

\newcommand\Z{\mathbb{Z}}

\newcommand\C{\mathbb{C}}

\newcommand\T{\mathbb{T}}

\newcommand{\CE}{\mathcal{E}}

\newcommand{\CR}{\mathcal{R}}

\newcommand{\CB}{\mathcal{B}}

\newcommand{\CI}{\mathcal{I}}

\newcommand{\CX}{\mathcal{X}}
\newcommand{\CY}{\mathcal{Y}}
\newcommand{\CS}{\mathcal{S}}

\newcommand{\wh}{\widehat}

\begin{document}
\title{Quantitative bounds for corners with a perfect-power difference}

\author[Shao]{Xuancheng Shao}
\address{Department of Mathematics, University of Kentucky\\
Lexington, KY 40506\\
USA}
\email{xuancheng.shao@uky.edu}
\thanks{XS was supported by NSF grant DMS-2452462.}

\author[Wijaya]{Laurence Wijaya}
\address{Department of Mathematics, University of Kentucky\\
Lexington, KY 40506\\
USA}
\email{laurence.wijaya@uky.edu}

\begin{abstract}
Fix an integer $k\geq 2$. We show that if $A\subset [N]^2$ contains no corner $(x,y),(x+z^k,y),(x,y+z^k)$ with $z$ a positive integer, then $|A|\leq N^2\exp(-(\log\log\log N)^{c_k})$ for some $c_k>0$ and all sufficiently large $N$. The proof combines the inverse theorem of Kravitz, Kuca and Leng for polynomial corners with an energy increment on square grids in $[N]^2$ whose common differences are perfect $k$-th powers.
\end{abstract}

\maketitle

\section{Introduction}

The multidimensional polynomial Szemer\'edi theorem of Bergelson and Leibman \cite{BL} implies that, for fixed polynomial maps $P_1,\ldots,P_m:\Z\to\Z^d$ with integer coefficients and $P_i(0)=0$, every subset of $[N]^d$ of density at least $\delta>0$ contains a configuration $x,x+P_1(z),\ldots,x+P_m(z)$ with $z$ a positive integer, provided that $N$ is sufficiently large in terms of $\delta$. The ergodic proof gives no explicit dependence of $N$ on $\delta$. Obtaining a decent quantitative bound, a bound for $N$ by a tower of exponentials of fixed height in $1/\delta$, remains open in general.

Write $[N] = \{1,2,\cdots,N\}$. Fix a positive integer $k\geq 2$. We consider the special case of the Bergelson-Leibman theorem, concerning polynomial corners of the form
\begin{equation}\label{eq:corner}
(x, y), \ \ (x+z^k, y), \ \ (x,y+z^k),
\end{equation}
where $z$ is a positive integer.

\begin{theorem}\label{thm:main}
Fix a positive integer $k \geq 2$ and let $N$ be sufficiently large. If $A \subset [N]^2$ lacks corners of the form \eqref{eq:corner}, then
$$
|A| \leq N^2 \exp(-(\log\log\log N)^{c_k})
$$
for some constant $c_k>0$ depending only on $k$.
\end{theorem}

This appears to be the first bound of fixed exponential height for such patterns, and answers the integer case of a question of Peluse \cite[Problem~3.17]{PelSurvey}.

\subsection{Related works}

We mention some related works on obtaining quantitative bounds for multi-dimensional patterns related to \eqref{eq:corner}.

\subsubsection*{One-dimensional results} A closely related one-dimensional analogue of \eqref{eq:corner} is an arithmetic progression whose common difference is a perfect $k$-th power:
$$
x, \ \ x+z^k, \ \ \cdots,\ \ x+(\ell-1)z^k.
$$
Prendiville \cite{Pr} obtained a density bound of $O((\log\log N)^{-c})$ for such progressions of any fixed length $\ell$. Altman and Sawhney \cite[Theorem~1.1]{AltSaw} obtained a density bound $O((\log\log\log N)^{-c})$ for progressions with common difference $P(z)$ for any fixed polynomial $P$ with $P(0)=0$. For $\ell=3$, Peluse, Sah and Sawhney \cite{PSS} proved a density bound of fixed exponential height for common difference $z^2-1$. Kravitz, Kuca and Leng \cite[Corollary~1.3]{KKL} obtained the bound $O_P(\exp(-(\log\log N)^{c_P}))$ for three-term progressions with common difference $P(z)$ whenever $P$ has a simple integer root. See also \cite{PPInvent,PP,PelDistinct,SW} for results for polynomials with distinct degrees.

\subsubsection*{Linear corners}
In the multidimensional setting, bounds of this type are known only for a few families of polynomial configurations. The problem for linear corners (the $k=1$ case of \eqref{eq:corner}) was first studied by Ajtai and Szemer\'edi \cite{AS}, but a decent quantitative bound for linear corners had to wait until Shkredov's work \cite{Shk}. He obtained a density bound of $O((\log\log N)^{-c})$. See also \cite{ShkG} for the extension to arbitrary finite abelian groups and \cite{LM} for the finite field model. More recently, Jaber, Liu, Lovett, Ostuni and Sawhney \cite{JLL} proved that a corner-free subset of $G^2$, for a finite abelian group $G$, has density at most $\exp(-(\log |G|)^c)$ for some absolute $c>0$. For subsets of $[N]^2$, this quasi-polynomial bound matches Behrend's construction of corner-free sets (apart from the exponent $c$).

\subsubsection*{Polynomial corners}
For polynomial corners $(x,y), (x+P(z),y), (x,y+P(z))$, Kravitz, Kuca and Leng \cite{KKL} obtained a triple-logarithmic density bound when $P$ has a simple integer root, and it was observed in \cite{Wij} that inserting the recent linear corners bound \cite{JLL} into the argument of \cite{KKL} gives a density bound of $O(\exp(-(\log\log N)^c))$. Their density bound applies to, for example, $P(z)=z^2+z$, but does not apply to $P(z)=z^k$ for $k \geq 2$, since their method uses a clever transference idea which allows one to replace $P(z)$ by a monomial which is essentially the lowest degree term in $P(z)$. However, a key ingredient in their work, the inverse theorem for the counting operator (building on their companion work on quantitative concatenation \cite{KKLConcat}), applies to arbitrary $P(z)$ and also plays a key role in our work. See also \cite{PPS,GMZ} for results on the configuration $(x,y), (x+z,y),(x,y+z^2)$ and its generalization in higher dimensions.

\subsection{Proof ideas}

The key input in the proof of Theorem \ref{thm:main} is the inverse theorem for the counting operator
$$
\Lambda(f_0,f_1,f_2) = \E_{x,y \in [N]} \E_{z \in [N^{1/k}]} f_0(x,y) f_1(x+z^k,y) f_2(x,y+z^k)
$$
established by Kravitz, Kuca and Leng \cite{KKL}, which combines the degree-lowering argument with the higher-order box norm control supplied by their companion paper \cite{KKLConcat}. For linear corners, the corresponding inverse theorem is part of Shkredov's argument \cite{Shk}. See also Green's exposition \cite{Green} in the finite field setting.

If $A\subset [N]^2$ is a subset with density $\delta$ which contains no corner of the form \eqref{eq:corner}, then $\Lambda(1_A,1_A,1_A) = 0$ and $\Lambda(\delta,\delta,\delta)\asymp\delta^3$ (where we write $\delta$ for the constant function on $[N]^2$). Since
$$
\Lambda(1_A,1_A,1_A) - \Lambda(\delta,\delta,\delta) = \Lambda(1_A-\delta, 1_A,1_A) + \Lambda(\delta,1_A-\delta, 1_A) + \Lambda(\delta,\delta,1_A-\delta),
$$
one of the three counting operators on the right-hand side has absolute value $\gg \delta^3$. For convenience, assume that
$$
|\Lambda(1_A-\delta, 1_A, 1_A)| \gg \delta^3.
$$
The inverse theorem then applies to give correlation of $1_A-\delta$ with a coordinate function $(x,y)\mapsto b_1(x)b_2(y)$. This is essentially the same as correlation with a product set $1_{U\times V}$ for some $U \times V \subset [N]^2$:
\begin{equation}\label{eq:intro-correlation}
\big|\E_{x,y \in [N]} (1_A(x,y)-\delta) 1_{U\times V}(x,y)\big| \geq \exp(-\log^C(1/\delta)).
\end{equation}
A natural way to use this information is to obtain a density increment of $A$ on a product set $U \times V$, and then proceed with $A \cap (U\times V)$ inside $U \times V$. This would work if $U,V$ were intervals or arithmetic progression with a common $k$th power common difference. Unfortunately, this structural information on $U,V$ is not available from the inverse theorem.

For linear corners, Shkredov \cite{Shk} was able to implement this general strategy by iterating the density increment on smaller product sets $U'\times V'$ with $U',V'$ Fourier uniform. To make density increment work on Fourier uniform sets, he developed a relative version of the inverse theorem in Fourier uniform host sets.
Peluse \cite{PelL} develops a related argument for the four-point $L$-shaped configuration $(x,y),(x,y+z),(x,y+2z),(x+z,y)$ over finite fields, using a relative inverse theorem in Gowers uniform host sets.

We adopt a different approach, and look for structured models for $1_A$, so that counting with $1_A$ is close to counting with the structured model at a certain scale. Specifically, for positive integers $q,Z$ with $(qZ)^k \leq N$ (which will  later be small powers of $N$), define the counting operator
$$
\Lambda_{q,Z}(f_0,f_1,f_2) =  \E_{x,y \in [N]} \E_{z \in [Z]} f_0(x,y) f_1(x+(qz)^k,y) f_2(x,y+(qz)^k).
$$
Compared with the original counting operator $\Lambda$, this counts corners with the side length restricted to a smaller scale and to be divisible by $q^k$. In fact, we will also need to restrict the ranges of $x,y$ in $\Lambda_{q,Z}$ to a smaller scale, which is quite important but we ignore this detail here.

Our goal is to obtain ``structured" functions $f_0,f_1,f_2$ such that
\begin{equation}\label{eq:approx}
\Lambda_{q,Z}(1_A,1_A,1_A) \approx \Lambda_{q,Z}(f_0,f_1,f_2)
\end{equation}
at some chosen scale $q,Z$. We do not go into the details here about what structured means, but examples of structured functions include
$$
f_0(x,y) = 1_X(x)1_Y(y), \ \ f_1(x,y)=1_S(x+y)1_Y(y), \ \ f_2(x,y)=1_X(x)1_S(x+y),
$$
or linear combinations of functions of this type. Indeed, these are precisely the type of functions produced by the inverse theorem.

For structured $f_0,f_1,f_2$, we use a Fourier analytic argument (Lemma \ref{lem:counting-structured}) to prove that 
$$
\Lambda_{q,Z}(f_0,f_1,f_2) \approx \E_{x,y\in [N]}f_0(x,y)f_1(x,y)f_2(x,y)
$$
for an appropriate scale $q,Z$. This proof resembles arguments used in the study of the popular version of the corners problem (for example, see \cite{Berger,FK}).
This would lead to the existence of corners in $A$, if we had the approximation \eqref{eq:approx}.

On the other hand, if the approximation \eqref{eq:approx} fails, then we can apply the inverse theorem to obtain correlation for one of $1_A-f_i$. Here we need a technical extension of the inverse theorem for $\Lambda_{q,Z}$, which we develop in Section \ref{sec:short-range}. Using this correlation, we can construct new structured functions $f_0',f_1',f_2'$, replacing $f_0,f_1,f_2$, for which we can hope for the approximation \eqref{eq:approx} at some new scale $q',Z'$.

This iteration procedure starts with the constant functions $f_0=f_1=f_2=\delta$, $q=1$, and $Z = \lfloor N^{1/k}\rfloor$. After each step, the functions $f_0,f_1,f_2$ get more complicated, but we show that the sum of their squared $L^2$-norms must increase by $\gg_{\delta}1$. Hence the process must terminate after $O_{\delta}(1)$ steps and we have the desired approximation \eqref{eq:approx}. The general structure of the iteration follows energy increment arguments in the literature on related problems (for example, see \cite{GT,PP,PPS,SW}).  

\subsection*{Paper organization}

In Section~\ref{sec:notations}, we introduce the coordinate factors used in our energy increment argument and record some preliminary estimates for conditional expectations. In Section~\ref{sec:short-range}, we prove a technical extension of the inverse theorem of Kravitz, Kuca and Leng \cite{KKL}. In Section~\ref{sec:structured}, we study the counting operator for structured functions, finding many ``popular" differences for the structured count.
We combine these results in Section~\ref{sec:energy-increment} to carry out an energy increment argument, and iterate this increment in Section~\ref{sec:proof} to prove Theorem~\ref{thm:main}.

\subsection*{AI statement}

The initial work was carried out by GPT-6.2 Astra, with the ideas of performing an energy increment argument coming from the authors. The authors then simplified and rewrote the proof. The authors take full responsibility for the results and their presentation.

\section{Notations and preliminary lemmas}\label{sec:notations}

We fix the positive integer $k \geq 2$ throughout. 

\begin{definition}[Grids]\label{def:grid}
A (square) grid $R\subset \Z^2$ is a set of the form $P\times Q$, where $P,Q$ are arithmetic progressions of the same common difference and the same length.
\end{definition}

We will work with grids $R = P \times Q$, where the common difference of $P,Q$ is a perfect $k$-th power.

We now turn to the terminology for factors, following conventions in \cite{GT}. A \emph{factor} $\CB$ on a finite set $X$ is a partition of $X$, and each part of the partition $B \in \CB$ is called an \emph{atom}. A function $f:X\rightarrow \C$ is called $\CB$-\emph{measurable} if it is constant on each atom. For $f:X\to\C$, the conditional expectation $\E(f\vert\CB)$ takes the value $\E_{x\in B}f(x)$ on each atom $B$. A factor $\CB'$ refines $\CB$ if each atom of $\CB'$ is contained in an atom of $\CB$. If $Y \subset X$, we write $\CB\vert_Y$ for the restriction of $\CB$ to $Y$, whose atoms are $B\cap Y$ for $B \in \CB$. If $Z \subset X$, the refinement of $\CB$ by $Z$ is the factor whose atoms are $B \cap Z$ and $B \cap (X\setminus Z)$ for $B \in \CB$. 

We define the $L^p$-norm of a function $f: X\rightarrow\C$ on a finite set $X$ by
$$
\|f\|_{L^p(X)}^p = \E_X |f|^p.
$$
In our argument, we will use factors $\CB_0,\CB_1,\CB_2$ on a grid $R$ which are induced by a triple of coordinate factors $(\CX,\CY,\CS)$ on $R$, defined as follows.

\begin{definition}[Coordinate factors]\label{def:factor}
Let $R = P \times Q$ be a grid. A triple of coordinate factors $(\CX, \CY, \CS)$ on $R$ consists of factors $\CX, \CY, \CS$ on $P, Q, P+Q$, respectively. Define the induced factors $\CB_0,\CB_1,\CB_2$ on $R$  as follows.
\begin{itemize}
\item The atoms of $\CB_0$ are of the form $\{(x,y)\in R: x \in U,y\in V\}$, where $U,V$ are atoms of $\CX,\CY$, respectively.
\item The atoms of $\CB_1$ are of the form $\{(x,y)\in R: x+y \in U, y \in V\}$, where $U,V$ are atoms of $\CS,\CY$, respectively.
\item The atoms of $\CB_2$ are of the form $\{(x,y)\in R: x \in U, x+y \in V\}$, where $U,V$ are atoms of $\CX,\CS$, respectively.
\end{itemize}
We say that $(\CX,\CY,\CS)$ has complexity at most $K$ if each of them has at most $K$ atoms. (Thus each $\CB_i$ has at most $K^2$ atoms).
\end{definition}

See \cite{Berger} for the use of these three coordinate partitions in the popular version of the linear corners theorem.

We record two lemmas concerning the conditional expectations onto various factors. The first is a consequence of H\"{o}lder's inequality, and is a special case of 
\cite[Lemma~1.6]{Chu}.

\begin{lemma}[H\"{o}lder]\label{lem:Holder}
Let $X$ be a finite set and let $f: X\rightarrow [0,1]$ be a function with $\alpha = \E_Xf$. Let $\CB_0,\CB_1,\CB_2$ be factors on $X$. For $i \in \{0,1,2\}$, let $f_i = \E(f\vert\CB_i)$.
Then
$$
\E_{x\in X} f_0(x)f_1(x)f_2(x)\geq\alpha^4.
$$
\end{lemma}

\begin{proof}
We write
$$
f = (ff_0f_1f_2)^{1/4} (f/f_0)^{1/4} (f/f_1)^{1/4} (f/f_2)^{1/4}
$$
with the convention that $f(x)/f_i(x)=1$ if $f_i(x)=0$ (in which case we must also have $f(x)=0$). By H\"{o}lder's inequality, we have
$$
\alpha^4 = (\E_X f)^4 \leq (\E_X ff_0f_1f_2) (\E_X f/f_0) (\E_X f/f_1) (\E_X f/f_2).
$$
By the definition of $f_i$, the average of $f/f_i$ is $1$ on each atom of $\CB_i$, and hence $\E_Xf/f_i = 1$. It follows that
$$
\alpha^4 \leq \E_X ff_0f_1f_2 \leq \E_X f_0f_1f_2.
$$
This completes the proof.
\end{proof}

\begin{lemma}[Pythagorean]\label{lem:pyth}
Let $X$ be a finite set and let $f: X\rightarrow\C$ be a function. Let $\CB$ be a factor on $X$ and let $\CR$ be a partition of $X$. For $R\in\CR$, let $\CB_R$ be a factor on $R$ refining $\CB\vert_R$, and let $f_R = \E(f\vert\CB_R)$. Let $g = \E(f\vert\CB)$. Then
$$
\sum_{R\in\CR} \frac{|R|}{|X|}\big(\|f_R\|_{L^2(R)}^2 - \|f_R-g\|_{L^2(R)}^2\big) = \|g\|_{L^2(X)}^2.
$$
\end{lemma}

\begin{proof}
Let $\CB'=\cup_{R\in\CR}\CB_R$ be the factor on $X$ obtained by combining all the partitions $\CB_R$. Then $\CB'$ refines $\CB$. The function $F=\E(f\vert\CB')$ agrees with $f_R$ on each $R$, and $g=\E(F\vert\CB)$. Hence $F-g$ is orthogonal to $g$ in $L^2(X)$, giving
$$
\|F\|_{L^2(X)}^2-\|F-g\|_{L^2(X)}^2=\|g\|_{L^2(X)}^2.
$$
Splitting the two norms on the left over $R\in\CR$ gives the desired identity.
\end{proof}

This identity will be the foundation for energy increment in Section \ref{sec:energy-increment}, applied with $X$ a grid and $\CR$ a partition into subgrids. Once we show that $f_R-g$ has large $L^2(R)$-norm for many grids $R$, this guarantees the existence of a grid $R$ such that $\|f_R\|_{L^2(R)}$ is increased from $\|g\|_{L^2(X)}$.

\section{The inverse theorem}\label{sec:short-range}

We first adapt the inverse theorem of Kravitz, Kuca and Leng \cite[Theorem~1.2]{KKL}, where the variable $z$ is restricted to a shorter range $z \leq \lambda N^{1/k}$ for fixed $0<\lambda<1$.

\begin{theorem}[Inverse theorem]\label{thm:short-range-inverse}
Fix $\lambda \in (0,1)$, and let $Z = \lfloor \lambda N^{1/k}\rfloor$. Let $f_0,f_1,f_2:\Z^2\rightarrow\C$ be $1$-bounded functions supported on $[N]^2$. Suppose that
$$
\Big|\E_{x,y \in [N]} \E_{z \in [Z]} f_0(x,y) f_1(x+z^k,y) f_2(x,y+z^k)\Big| \geq \delta
$$ 
for some $\delta \in (0,1/10)$, and suppose that $N \geq \exp(\log^C(1/\delta))$ for some sufficiently large constant $C$. Then for each $i \in\{0,1,2\}$, there are subsets $U,V\subset \Z$ satisfying
$$
\Big|\E_{x,y\in [N]} f_i(x,y) 1_{U\times V}(\pi_i(x,y))\Big| \geq \exp(-\log^{O(1)}(1/\delta)).
$$
Here the coordinate maps $\pi_0,\pi_1,\pi_2$ are given by
$$
\pi_0(x,y) = (x,y), \ \  \pi_1(x,y) = (x+y,y), \ \ \pi_2(x,y) = (x,x+y).
$$
\end{theorem}

In this statement and its proof, all implied constants are allowed to depend on $\lambda$ in addition to $k$. The $\lambda=1$ case follows immediately from \cite[Theorem~1.2]{KKL}. We treat the case of general $\lambda$ by reducing to the $\lambda=1$ case, essentially by changing the range from $z \in [Z]$ to $z \in [N^{1/k}]$. For $i=0$, this is achieved by enforcing the condition $z \leq Z$ from restrictions on the $x$-coordinates.

\begin{proof}
We prove the conclusion for $i=0$, as the other cases are similar. Let $\CI$ be a partition of $[N]$ into intervals of length between $\delta Z^k/200$ and $\delta Z^k/100$. Thus $|\CI| \ll \delta^{-1}$. Splitting $x\in [N]$ into intervals in $\CI$, we have by hypothesis that 
$$
\frac{1}{|I|NZ}\Big|\sum_{x \in I,y\in [N],z \in [Z]}f_0(x,y) f_1(x+z^k,y) f_2(x,y+z^k)\Big| \geq \delta/2
$$
for a proportion $\gg\delta$ of the intervals in $I\in \CI$. Fix one such $I$. In the average above, we may restrict to those terms with $x+z^k \leq \min I + Z^k$ (where $\min I$ denotes the smallest element in the interval $I$), at the cost of a negligible error. Indeed, if $x+z^k > \min I + Z^k$, then $Z^k-|I| < z^k \leq Z^k$ and the number of such $z\in [Z]$ is at most
$$
Z - (Z^k-|I|)^{1/k} + 1 \leq \Big(\frac{|I|}{Z^k}+\frac{1}{Z}\Big)Z \leq \frac{\delta}{10}Z.
$$
It follows that
$$
\frac{1}{|I|NZ}\Big|\sum_{x,y\in [N],z \in [Z]} f_0(x,y)\big[f_1(x+z^k,y)1_{x+z^k\leq \min I+Z^k}\big]\big[f_2(x,y+z^k)1_{x\in I}\big]\Big| \gg \delta.
$$
We may replace the condition $z \in [Z]$ above by $z \in [N^{1/k}]$. Indeed, if the summand does not vanish, then $x\in I$ and $x+z^k \leq \min I+Z^k$, and hence $z^k \leq \min I + Z^k-x\leq Z^k$. Now apply \cite[Theorem~1.2]{KKL} to the three functions
$$
f_0, \ \ (x,y)\mapsto f_1(x,y)1_{x \leq \min I + Z^k}, \ \ (x,y)\mapsto f_2(x,y)1_{x\in I}.
$$
This gives $1$-bounded functions $b_1,b_2:\Z\rightarrow\C$ such that
$$
\big|\E_{x,y\in [N]} f_0(x,y)b_1(x)b_2(y)\big| \geq \exp(-\log^{O(1)}(1/\delta)).
$$
Finally, to obtain the desired correlation with $1_{U\times V}(x,y)$, we may first assume that $b_1,b_2$ take non-negative real values by splitting them into real and imaginary parts and then positive and negative parts. Then write
$$
b_1(x) = \int_0^1 1_{b_1(x)>t} dt, \ \ b_2(y) = \int_0^1 1_{b_2(y)>t}dt.
$$
By the triangle inequality, there exist $t_1,t_2\in [0,1]$ such that
$$
\Big|\E_{x,y\in [N]} f_0(x,y) 1_{b_1(x)>t_1} 1_{b_2(y)>t_2}\Big| \geq \exp(-\log^{O(1)}(1/\delta)).
$$
This concludes the proof by taking $U = \{x\in \Z: b_1(x)>t_1\}$ and $V = \{y \in \Z: b_2(y)>t_2\}$.
\end{proof}

As a corollary, we deduce from Theorem \ref{thm:short-range-inverse} an inverse theorem, where $z$ is restricted to be divisible by some $r$ and to a short scale $Z$ with $N \geq (rZ)^k$. For convenience, we make the assumption that $N$ is divisible by $(rZ)^k$, which in practice can always be ensured if $N$ is a lot larger than $(rZ)^k$, at the cost of a small error.

\begin{corollary}\label{cor:inverse}
Let $r,Z,N$ be positive integers, with $N$ divisible by $(rZ)^{k}$. Let $f_0,f_1,f_2:\Z^2\rightarrow\C$ be $1$-bounded functions supported on $[N]^2$. Suppose that
$$
\Big|\E_{x,y \in [N]} \E_{z \in [Z]} f_0(x,y) f_1(x+(rz)^k,y) f_2(x,y+(rz)^k)\Big| \geq \delta
$$ 
for some $\delta \in (0,1/10)$, and suppose that $Z \geq \exp(\log^C(1/\delta))$ for some sufficiently large constant $C$. Let $\CR$ be the partition of $[N]^2$ into grids $R=P\times Q$, where $P,Q$ have common difference $r^k$ and the same length $Z^k$. For each $i \in \{0,1,2\}$, there is a collection $\CR_i\subset\CR$ with $|\CR_i| \gg \delta |\CR|$, such that on every grid $R = P\times Q$ in $\CR_i$, there are subsets $U,V\subset \Z$ satisfying
$$
\Big|\E_{(x,y)\in R} f_i(x,y) 1_{U\times V}(\pi_i(x,y))\Big| \geq \exp(-\log^{O(1)}(1/\delta)).
$$
Here the coordinate maps $\pi_0,\pi_1,\pi_2$ are given by
$$
\pi_0(x,y) = (x,y), \ \  \pi_1(x,y) = (x+y,y), \ \ \pi_2(x,y) = (x,x+y).
$$
\end{corollary}

\begin{proof}
Let $\CR$ be the partition of $[N]^2$ as in the statement. We prove the conclusion for $i=0$, as the other cases are similar. By hypothesis, we have
$$
\big|\E_{(x,y) \in R} \E_{z \in [Z]} f_0(x,y) f_1(x+(rz)^k,y) f_2(x,y+(rz)^k)\big| \gg \delta
$$
for a proportion $\gg\delta$ of the grids $R \in \CR$. Let $\CR_i$ be the collection of such grids. For $R \in \CR_i$, write $R = (a + r^k\cdot [Z^k])\times (b+r^k\cdot [Z^k])$ for some $a,b\in \Z$. By a change of variables, we have
$$
\Big|\E_{x,y \in [Z^k]} \E_{z \in [Z]} g_0(x,y) g_1(x+z^k,y) g_2(x,y+z^k)\Big| \gg \delta,
$$
where $g_i(x,y)=f_i(r^kx+a,r^ky+b)$. For $x,y \in [Z^k]$ and $z \in [Z]$, both $x+z^k$ and $y+z^k$ are at most $2Z^k$. Hence
$$
\frac{1}{Z^{2k}}\Big|\sum_{x,y\in\Z} \E_{z \in [Z]} (g_01_{[Z^k]^2})(x,y) (g_11_{[2Z^k]^2})(x+z^k,y) (g_21_{[2Z^k]^2})(x,y+z^k)\Big| \gg \delta.
$$
The three functions above are all supported on $[2Z^k]^2$. By Theorem \ref{thm:short-range-inverse} (applied with $N = 2Z^k$ and $\lambda = 2^{-1/k}$), there are subsets $U',V'\subset \Z$ satisfying
$$
\big|\E_{x,y\in [2Z^k]} (g_01_{[Z^k]^2})(x,y)1_{U'\times V'}(\pi_0(x,y))\big| \geq \exp(-\log^{O(1)}(1/\delta)).
$$
It follows that
$$
\big|\E_{x,y\in [Z^k]} g_0(x,y)1_{U'\times V'}(\pi_0(x,y))\big| \geq \exp(-\log^{O(1)}(1/\delta)).
$$
The desired conclusion for $f_0$ follows by taking
$$
U = \{r^kx+a: x \in U'\}, \ \ V = \{r^ky+b: y \in V'\}.
$$
This completes the proof.
\end{proof}

\section{Counting with structured functions}\label{sec:structured}

In this section, we study the counting operator with structured functions (functions measurable with respect to the three coordinate factors). The conclusion of Lemma \ref{lem:counting-structured} resembles a popular difference result, saying that
the corner count stays close to its expected value throughout a progression. The proof uses Fourier analysis and the progression is obtained from a Bohr set via simultaneous Diophantine approximation.

\begin{lemma}[Counting with structured functions]\label{lem:counting-structured}
Let $R=P\times Q$ be a grid, where $P,Q$ are arithmetic progressions of the same common difference $q^k$ for some positive integer $q$ and the same length $N$.
Let $\CB_0,\CB_1,\CB_2$ be factors on $R$ induced by a triple of coordinate factors $(\CX, \CY,\CS)$ of complexity at most $K$. Let $f_0,f_1,f_2:\Z^2\rightarrow\C$ be $1$-bounded functions supported on $R$, such that $f_i$ is $\CB_i$-measurable for each $i$. Let $\eta \in (0,1/10)$, and assume that $N \geq \exp((K/\eta)^C)$ for some sufficiently large constant $C$. We can find positive integers $r \leq N^{1/(10k)}$ and $D \geq N^{(K/\eta)^{-O(1)}}$, such that
$$
\Big|\E_{(x,y)\in R}f_0(x,y)f_1(x+(qr)^kd,y)f_2(x,y+(qr)^kd) - \E_{(x,y)\in R}f_0(x,y)f_1(x,y)f_2(x,y)\Big| \leq \eta
$$
for every $1 \leq d \leq D$.
\end{lemma}

\begin{proof}
By translating and rescaling, we may assume that $R = [N]^2$.
Recall the definition of $\CB_0,\CB_1,\CB_2$ from Definition \ref{def:factor}. Since $f_i$ is $\CB_i$-measurable, for $x,y\in [N]$ we may write
\begin{align*}
 f_0(x,y)&=F_0(\CX(x),\CY(y)),\\
 f_1(x,y)&=F_1(\CS(x+y),\CY(y)),\\
 f_2(x,y)&=F_2(\CX(x),\CS(x+y)),
\end{align*}
where $F_0,F_1,F_2$ are $1$-bounded functions on $\CX\times\CY, \CS\times\CY,\CX\times\CS$, respectively. Consider
$$
T(h) := \Lambda_R(f_0,f_1,f_2;h) = \E_{x,y \in [N]}f_0(x,y)f_1(x+h,y)f_2(x,y+h).
$$
In particular, we have
$$
T(0) = \E_{x,y\in [N]}f_0(x,y)f_1(x,y)f_2(x,y).
$$ 
We can write
$$
T(h) = \E_{x,y\in [N]} 1_{x+h\leq N}1_{y+h\leq N}F_0(\CX(x), \CY(y)) F_1(\CS(x+y+h),\CY(y)) F_2(\CX(x), \CS(x+y+h)).
$$
For $1 \leq h \leq N^{1/2}$ (say), the restrictions $1_{x+h \leq N}$ and $1_{y+h\leq N}$ above can be dropped with an error $O(N^{-1/2})$.
Writing $X,Y,S$ for the atoms $\CX(x),\CY(y),\CS(x+y+h)$, respectively, we have
$$
T(h) = \sum_{X,Y,S} F_0(X,Y)F_1(S,Y)F_2(X,S) \E_{x,y\in [N]} 1_X(x)1_Y(y)1_S(x+y+h) + O(N^{-1/2}),
$$
where the sum is over all atoms $X,Y,S$ in $\CX,\CY,\CS$, respectively. Embed $[N]$ in $G = \Z/(4N)\Z$ (say) in the natural way. By Fourier analysis, we have
$$
\E_{x,y\in [N]} 1_X(x) 1_Y(y)1_S(x+y+h) = 16\sum_{\xi\in G} e(\xi h/(4N))\wh{1_{X}}(-\xi) \wh{1_{Y}}(-\xi) \wh{1_S}(\xi).
$$
Plugging this into the formula for $T(h)$ and subtracting the expression for $T(0)$, we have
\begin{equation}\label{eq:Th-T0}
|T(h) - T(0)| \ll \sum_{X,Y,S}\sum_{\xi\in G} \big|(e(\xi h/(4N))-1)\wh{1_{X}}(-\xi) \wh{1_{Y}}(-\xi) \wh{1_S}(\xi)\big| + O(N^{-1/2}).
\end{equation}
Let $\rho = \eta/K^3$ and let $\Gamma\subset G$ consist of all $\xi\in G$ such that $|\wh{1_S}(\xi)| \geq \rho$ for some atom $S$ in $\CS$. By Parseval, we have
$$
1 \geq \sum_{S\in\CS}\E_{x \in G}1_S(x) = \sum_{S\in\CS}\sum_{\xi\in G} |\wh{1_S}(\xi)|^2 \geq  \rho^2|\Gamma|.
$$
It follows that $|\Gamma| \leq \rho^{-2}$. Define the Bohr set
$$
B(\Gamma,\rho) := \Big\{h \in G: \max_{\xi\in\Gamma}\|\xi h/(4N)\|_{\T} < \rho\Big\}.
$$
By the definition of $\Gamma$, the contribution to the right-hand side in \eqref{eq:Th-T0} from those $\xi \notin\Gamma$ is 
$$
\ll \rho\sum_{X,Y,S}\sum_{\xi\notin\Gamma} \big|\wh{1_{X}}(-\xi) \wh{1_{Y}}(-\xi)\big|.
$$
By Cauchy-Schwarz and Parseval, this sum over $\xi$ above is at most $1$, and hence the expression above is $\ll \rho K^3 = \eta$ by our choice of $\rho$. Hence
$$
|T(h) - T(0)| \ll \sum_{X,Y,S}\sum_{\xi\in \Gamma} \Big|(e(\xi h/(4N))-1)\wh{1_{X}}(-\xi) \wh{1_{Y}}(-\xi) \wh{1_S}(\xi)\Big| + \eta.
$$
By the definition of the Bohr set, if $h \in B(\Gamma,\rho)$ then $|e(\xi h/(4N))-1| \ll \rho$ for all $\xi\in \Gamma$, and hence
$$
|T(h)-T(0)| \ll \rho\sum_{X,Y,S}\sum_{\xi\in\Gamma} \big|\wh{1_{X}}(-\xi) \wh{1_{Y}}(-\xi) \wh{1_S}(\xi)| + \eta.
$$
For the first term on the right-hand side above, use the trivial bound $|\wh{1_S}(\xi)| \leq 1$ and then apply Cauchy-Schwarz and Parseval as before to bound the sum over $\xi$ by $1$. We conclude for $h \in B(\Gamma,\rho)$ and $1 \leq h \leq N^{1/2}$ that
$$
|T(h) - T(0)| \ll \eta.
$$
By simultaneous Diophantine approximation (for example, \cite[Theorem~C]{LR}), we can find a positive integer $r \leq N^{1/(10k)}$ such that
$$
\max_{\xi\in\Gamma} \|r^k \xi/(4N)\|_\T \leq N^{-1/|\Gamma|^{O(1)}} \leq N^{-\rho^{O(1)}}.
$$
Choose $D \geq N^{(K/\eta)^{-O(1)}}$ to ensure that the quantity above is at most $D^{-2}$ and to ensure that $r^kD \leq N^{1/2}$. For $1 \leq d \leq D$, we thus have $r^kd \in B(\Gamma,\rho)$, and hence
$$
|T(r^kd) - T(0)| \ll \eta.
$$
This completes the proof.
\end{proof}

\section{The energy increment argument}\label{sec:energy-increment}

In this section we show that if $A$ contains no corner of the form \eqref{eq:corner}, then the discrepancy between the count for $1_A$ and the structured count from Section~\ref{sec:structured} yields an energy increment on a subgrid. This energy increment step is then iterated in Section \ref{sec:proof} to give the proof of Theorem \ref{thm:main}.

\begin{definition}[Energy]\label{def:energy}
Let $R = P\times Q$ be a grid, where $P,Q$ are arithmetic progressions of the same common difference $q^k$ for some positive integer $q$ and the same length $N$. Let $\CB_0,\CB_1,\CB_2$ be factors on $R$ induced by a triple of coordinate factors. Let $f: \Z^2\rightarrow [0,1]$ be a function supported on $R$. We define the energy
$$
\CE_f(R;\CB_0,\CB_1,\CB_2) := \sum_{i=0}^2\|f_i\|_{L^2(R)}^2,
$$
where $f_i = \E(f\vert \CB_i)$.
\end{definition}

\begin{lemma}[Energy increment]\label{lem:energy-increment}
Let $G = P\times Q$ be a grid, where $P,Q$ are arithmetic progressions of the same common difference $q^k$ for some positive integer $q$ and the same length $N$. Let $\CB_0,\CB_1,\CB_2$ be factors on $G$ induced by a triple of coordinate factors of complexity at most $K$. Let $f = 1_A$, where $A \subset G$ is a subset of density at least $\delta \in (0,1/10)$ without corners of the form \eqref{eq:corner}. Suppose that $N \geq \exp((K/\delta)^C)$ for some sufficiently large constant $C$.
Then there exists a subgrid $G' = P'\times Q' \subset G$, where $P',Q'$ are arithmetic progressions of the same common difference $(qr)^k$ for some positive integer $r$ and the same length at least $N^{(K/\delta)^{-O(1)}}$, and factors $\CB_0',\CB_1',\CB_2'$ on $G'$ induced by a triple of coordinate factors of complexity at most $2K$, such that
$$
\CE_f(G';\CB_0',\CB_1',\CB_2') \geq \CE_f(G;\CB_0,\CB_1,\CB_2) + \exp(-\log^{O(1)}(1/\delta)).
$$
\end{lemma}

\begin{proof}
By translating and rescaling, we may assume that $G = [N]^2$. For $i \in \{0,1,2\}$, let $f_i = \E(f\vert \CB_i)$. Thus
$$
\CE_f([N]^2;\CB_0,\CB_1,\CB_2) =  \sum_{i=0}^2 \|f_i\|_{L^2([N]^2)}^2.
$$
 We may assume that $N \geq \exp((K/\delta)^C)$ for some sufficiently large constant $C$. By Lemma \ref{lem:counting-structured}, we can find positive integers $r\leq N^{1/(10k)}$ and $D \geq N^{(K/\delta)^{-O(1)}}$ such that
$$
\Big|\E_{x,y\in [N]}f_0(x,y)f_1(x+r^kd,y)f_2(x,y+r^kd) - \E_{x,y\in [N]} f_0(x,y) f_1(x,y) f_2(x,y)\Big| \leq \delta^{4}/2
$$
for every $1 \leq d \leq D$. We may assume that $D \leq N^{1/4}$. By Lemma \ref{lem:Holder}, we have
$$
\E_{x,y\in [N]} f_0(x,y) f_1(x,y) f_2(x,y) \geq \delta^4.
$$
Let $Z = \lfloor D^{1/k}\rfloor$. It follows that
$$
\Big|\E_{x,y\in [N]} \E_{z\in [Z]}f_0(x,y)f_1(x+(rz)^k,y)f_2(x,y+(rz)^k)\Big| \gg \delta^4.
$$
On the other hand, since $f=1_A$ and $A$ contains no corners, we have
$$
\E_{x,y\in [N]} \E_{z \in [Z]}f(x,y)f(x+(rz)^k,y)f(x,y+(rz)^k) = 0.
$$
Expanding each $f_i=f-(f-f_i)$ and subtracting the two expressions above, we have
$$
\Big|\E_{x,y\in [N]} \E_{z\in [Z]}g_0(x,y)g_1(x+(rz)^k,y)g_2(x,y+(rz)^k)\Big| \gg \delta^4,
$$
where each $g_i$ is either $f$ or $f-f_i$, and $g_i=f-f_i$ for at least one $i$. Let $i$ be an index with $g_i = f-f_i$. Since $r^k\leq N^{1/10}$ and $Z^k\leq D\leq N^{1/4}$, we have $N\geq (rZ)^{2k}$. We may adjust $N$ slightly so that $N$ is divisible by $(rZ)^k$.
As in the statement of Corollary \ref{cor:inverse}, form a partition $\CR$ of $[N]^2$ into grids $R = P \times Q$, where $P,Q$ are arithmetic progressions of the same common difference $r^k$ and length $Z^k$. By the inverse theorem, there is a collection $\CR_i\subset\CR$ with $|\CR_i| \gg \delta^4 |\CR|$, such that for every grid $R = P\times Q$ in $\CR_i$, there are subsets $U_R,V_R\subset \Z$ satisfying
\begin{equation}\label{eq:UV-correlation}
\Big|\E_{(x,y)\in R} (f(x,y)-f_i(x,y)) 1_{U_R\times V_R}(\pi_i(x,y))\Big| \geq \exp(-\log^{O(1)}(1/\delta)).
\end{equation}
Suppose that the factors $\CB_0,\CB_1,\CB_2$ on $[N]^2$ are induced by the triple of coordinate factors $(\CX,\CY,\CS)$. For each grid $R=P\times Q$ in $\CR_i$, construct the triple of coordinate factors $(\CX_R,\CY_R,\CS_R)$ on $R$ as follows.
\begin{itemize}
\item If $i=0$, let $\CX_R$ be the refinement of $\CX\vert_P$ by $U_R$, let $\CY_R$ be the refinement of $\CY\vert_Q$ by $V_R$, and let $\CS_R=\CS\vert_{P+Q}$.
\item If $i=1$, let $\CS_R$ be the refinement of $\CS\vert_{P+Q}$ by $U_R$, let $\CY_R$ be the refinement of $\CY\vert_Q$ by $V_R$, and let $\CX_R=\CX\vert_P$.
\item If $i=2$, let $\CX_R$ be the refinement of $\CX\vert_P$ by $U_R$, let $\CS_R$ be the refinement of $\CS\vert_{P+Q}$ by $V_R$, and let $\CY_R=\CY\vert_Q$.
\end{itemize}

Let $\CB_{0,R},\CB_{1,R},\CB_{2,R}$ be the factors on $R$ induced by $(\CX_R,\CY_R,\CS_R)$. By construction, the set
$$
H_{i,R} := \{(x,y) \in R: \pi_i(x,y) \in U_R\times V_R\}
$$
is a union of atoms in $\CB_{i,R}$. For $j \in \{0,1,2\}$, let $f_{j,R}$ be the function on $R$ defined by $f_{j,R}= \E(f1_R\vert \CB_{j,R})$. Then
$$
\big|\E_R (f-f_i)1_{H_{i,R}}\big| = \big|\E_R (f_{i,R}-f_i)1_{H_{i,R}}\big| \leq \|f_{i,R}-f_i\|_{L^2(R)}.
$$
Combining this with \eqref{eq:UV-correlation}, we have
$$
\|f_{i,R} - f_i\|_{L^2(R)} \geq \exp(-\log^{O(1)}(1/\delta))
$$
for $R \in\CR_i$. For $R\notin \CR_i$, simply let $(\CX_R,\CY_R,\CS_R) = (\CX\vert_{P},\CY\vert_{Q},\CS\vert_{P+Q})$. By Lemma \ref{lem:pyth}, we have
$$
\sum_{R \in \CR}\frac{|R|}{N^2} \Big(\|f_{j,R}\|_{L^2(R)}^2 - \|f_{j,R}-f_j\|_{L^2(R)}^2\Big) = \|f_j\|_{L^2([N]^2)}^2.
$$
Summing over $j$ we obtain
$$
\begin{aligned}
\sum_{R\in\CR}\frac{|R|}{N^2}\Big(\sum_{j=0}^2\|f_{j,R}\|_{L^2(R)}^2 - \sum_{j=0}^2\|f_j\|_{L^2([N]^2)}^2\Big) &\geq \sum_{R \in \CR_i} \frac{|R|}{N^2}\|f_{i,R}-f_i\|_{L^2(R)}^2 \\
&\geq \exp(-\log^{O(1)}(1/\delta)).
\end{aligned}
$$
Hence there exists $R \in\CR$ such that
$$
\CE_f(R; \CB_{0,R},\CB_{1,R},\CB_{2,R}) \geq \CE_f([N]^2; \CB_0,\CB_1,\CB_2) + \exp(-\log^{O(1)}(1/\delta)).
$$
This gives the desired energy increment by taking $G'=R$ and $\CB_j' = \CB_{j,R}$.
\end{proof}

\section{Proof of Theorem \ref{thm:main}}\label{sec:proof}

In this section we deduce Theorem \ref{thm:main} by iterating Lemma \ref{lem:energy-increment}. 
Let $|A| = \delta N^2$. The quantitative bound
$$
\delta \leq \exp(-(\log\log\log N)^c)
$$
comes from the following calculations. By Lemma \ref{lem:energy-increment}, each step increases the energy by at least $\exp(-\log^{O(1)}(1/\delta))$. Thus the iteration process ends in $J \leq \exp(\log^{O(1)}(1/\delta))$ steps. At each step, the complexity of the coordinate factors is at most $2^J$. Each step reduces $\log N$, the logarithm of the side length of the grid, by a multiplicative factor of $(K/\delta)^{-O(1)}$, which is of the form $\exp(-O(J))$. Hence, at the end of the iteration, the logarithm of the side length of the grid is at least
$$
(\log N) \cdot \exp(-O(J^2)).
$$
Hence $N$ needs to be doubly exponential in $J$, leading to the desired quantitative bound.

We now turn to the details. Write $f=1_A$. We may assume that $\delta \in (0,1/10)$. We iteratively construct grids $G_j = P_j\times Q_j$, where $P_j,Q_j$ are arithmetic progressions of the same common difference $q_j^k$ for some positive integer $q_j$ and the same length $L_j$, along with factors $\CB_0^{(j)}, \CB_1^{(j)}, \CB_2^{(j)}$ on $G_j$ induced by a triple of coordinate factors of complexity at most $K_j$. Initially at $j=0$, we take $G_0 = [N]\times [N]$ and $\CB_0^{(0)},\CB_1^{(0)},\CB_2^{(0)}$ to be the trivial factors with a single atom. At each step of the iteration, we will increase the energy
$$
\CE_j := \CE_f(G_j; \CB_0^{(j)},\CB_1^{(j)},\CB_2^{(j)})
$$
as in Definition \ref{def:energy}. At $j=0$, we have $\CE_0 = 3\delta^2$.
Suppose that $G_j, \CB_0^{(j)},\CB_1^{(j)},\CB_2^{(j)}$ have been constructed for some $j \geq 0$, with $\CE_j \geq \CE_0 = 3\delta^2$. Since $\CE_j \leq 3\E_{G_j}f$, this implies that the restriction $f\vert_{G_j}$ has average at least $\delta^2$. We may assume that 
$$
\log L_j \geq (K_j/\delta)^C
$$ 
for some sufficiently large constant $C$. Otherwise we stop the iteration.
Apply Lemma \ref{lem:energy-increment} with $A \cap G_j$, which is a subset of density at least $\delta^2$ without corners. This gives a subgrid $G_{j+1} = P_{j+1}\times Q_{j+1} \subset G_j$, where $P_{j+1}, Q_{j+1}$ are arithmetic progressions of the same common difference $(q_jr)^k$ for some positive integer $r$ and the same length $L_{j+1}$ with
$$
\log L_{j+1}  \geq (K_j/\delta)^{-O(1)}(\log L_j),
$$
and factors $\CB_0^{(j+1)}, \CB_1^{(j+1)}, \CB_2^{(j+1)}$ on $G_{j+1}$ induced by a triple of coordinate factors of complexity at most $K_{j+1}=2K_j$, such that
$$
\CE_{j+1} \geq \CE_j + \exp(-\log^{O(1)}(1/\delta)).
$$
Since $\CE_j \leq 3$, the process must be terminated after $J \leq \exp(\log^{O(1)}(1/\delta))$ steps. Since $K_j = 2^j$ and
$$
\log L_j \geq \delta^{O(J^2)} \log N,
$$
the stopping condition $\log L_J \leq (K_J/\delta)^{O(1)}$ implies that $\log N \leq \delta^{-O(J^2)}$. This leads to the desired upper bound on $\delta$.

\bibliographystyle{plain}

\end{document}